\documentclass[11pt]{amsart}
\usepackage[T1]{fontenc}
\usepackage{lmodern}
\usepackage{amsmath,amssymb,amsthm}
\usepackage[margin=1in]{geometry}
\usepackage{microtype,enumitem}
\usepackage[colorlinks=true,linkcolor=blue,citecolor=blue,urlcolor=blue]{hyperref}

\newtheorem{maintheorem}{Theorem}
\newtheorem{thm}{Theorem}[section]
\newtheorem{lem}[thm]{Lemma}
\newtheorem{prop}[thm]{Proposition}
\newtheorem{cor}[thm]{Corollary}
\theoremstyle{remark}
\newtheorem{rem}[thm]{Remark}

\newcommand{\Z}{\mathbb Z}
\newcommand{\Q}{\mathbb Q}
\DeclareMathOperator{\GL}{GL}
\DeclareMathOperator{\SL}{SL}
\DeclareMathOperator{\Aut}{Aut}
\DeclareMathOperator{\Fix}{Fix}
\DeclareMathOperator{\dom}{dom}
\DeclareMathOperator{\ran}{ran}
\DeclareMathOperator{\rank}{rank}
\DeclareMathOperator{\id}{id}
\newcommand{\Bcal}{\mathcal B}
\newcommand{\Minus}{\mathbin{-}}

\setlist[enumerate]{itemsep=3pt,topsep=5pt}

\title[Linearity and finite stature]{Linearity and finite stature for primitive\\graphs of free abelian groups}
\author[D.~T.~Wise]{Daniel T. Wise}
\email{daniel.wise@weizmann.ac.il}
\address{Dept. of Mathematics\\
Weizmann Institute of Science}
\subjclass[2020]{Primary 20E06; Secondary 20H20, 20E26}
\thanks{Research supported by ISF OR grant number 4128/25.}
\date{\today}
\begin{document}

\begin{abstract}
Let $G$ split as a finite connected reduced graph of finitely generated free abelian groups
whose edge images are direct summands.
Then $G$ is linear if and only if its vertex groups have finite stature.
In this case we construct an embedding into $\SL_N(\Q[u])$.
Otherwise $G$ contains an amalgam $(B\rtimes_M\Z)*_E(E\times\Z)$,
where $E$ is a direct summand of $B$ with infinite $M$-orbit.
We prove that every such amalgam is nonlinear over every field.
\end{abstract}

\maketitle

\section{Introduction}\label{sec:introduction}

Primitive tubular groups are linear \cite{Wise}.
I expected the same to hold for every finite primitive graph of finitely generated free abelian groups.
Here a graph of groups is \emph{primitive} if each edge image is a direct summand of its incident vertex group.
It is \emph{reduced} if neither attaching map of a non-loop edge is surjective.
A group is \emph{linear} if it has a faithful finite-dimensional representation over a field.

The double of the integral Heisenberg group along a standard noncentral generator is already a counterexample.
Write
$$
 H=\langle a,b,t\mid [a,b]=[t,b]=1,\quad tat^{-1}=ab\rangle,
 \qquad D=H*_{\langle a\rangle}H.
$$
Use subscripts to distinguish the two copies of $b$ and $t$.
Writing each factor as $\Z^2\rtimes\Z$ gives a reduced primitive splitting of $D$
with vertex groups $A_i=\langle a,b_i\rangle$.
Since $A_1\cap A_2=\langle a\rangle$ and $t_1$ normalizes $A_1$,
$$
 A_1\cap t_1^jA_2t_1^{-j}=\langle ab_1^j\rangle\qquad(j\in\Z).
$$
These intersections are pairwise distinct.

For a splitting of $G$ with vertex groups $A_v$, the vertex groups have \emph{finite stature} if, for each $A_v$,
only finitely many subgroups
$$
 A_v\cap\bigcap_{j\in J}g_jA_{v_j}g_j^{-1}
$$
occur, where $J$ is arbitrary and $g_j\in G$.
This agrees with \cite[def~1.1]{HW} for torsion-free abelian vertex groups: conjugacy within $A_v$ is trivial,
and its only finite subgroup is trivial.
The intersections are precisely the pointwise stabilizers of subtrees containing the chosen lift of $v$
in the Bass--Serre tree.

For a finite-rank free abelian group $B$, an automorphism $M$ of $B$, and a direct summand $E\leq B$, let
\begin{equation}\label{eq:obstruction}
 \Bcal(B,M,E)=(B\rtimes_M\langle t\rangle)*_E(E\times\langle s\rangle),
 \qquad tbt^{-1}=M(b).
\end{equation}
This is an \emph{infinite-orbit amalgam} if the $M^j(E)$ are pairwise distinct for $j\in\Z$.

\begin{samepage}
\begin{maintheorem}\label{thm:graphs}
Let $G$ split as a finite connected reduced primitive graph of finitely generated free abelian groups,
with vertex groups $A_v$.
The following are equivalent.
\begin{enumerate}[label=\textnormal{(\roman*)}]
\item the vertex groups have finite stature in $G$;
\item $G$ is linear over some field;
\item $G$ embeds in $\SL_N(\Q[u])$ for some $N$;
\item $G$ contains no subgroup isomorphic to an infinite-orbit amalgam $\Bcal(B,M,E)$.
\end{enumerate}
When these conditions fail, the forbidden subgroup can be chosen with $2\leq\rank B\leq\max_v\rank A_v$.
\end{maintheorem}
\end{samepage}

We first treat multiple HNN extensions, and then pass to general graphs in Section~\ref{sec:graphs}.

The Heisenberg double $D$ is residually finite and nonlinear over
every field (Corollary~\ref{cor:Heisenberg}). It disproves the
conjecture of Metaftsis--Raptis--Varsos that residual finiteness implies
linearity for finite graphs of finitely generated abelian groups
\cite[\S1, p.~997]{MRV}.
Their definition allows commutative coefficient rings.
Mathieu's criterion \cite[\S3.4, cor~2]{Mathieu} excludes linearity over such rings as well:
both factors properly contain $\langle a\rangle$, and
$\langle a\rangle\cap t_1\langle a\rangle t_1^{-1}
=\langle a\rangle\cap\langle ab_1\rangle=1$.

For a single HNN extension with finitely generated abelian base and proper associated subgroups,
residual finiteness is equivalent to $\Z$-linearity \cite[cor~3.5, p.~1002]{MRV}.
The counterexample $\Gamma$ in Corollary~\ref{cor:Heisenberg} has two stable letters.

The positive direction adapts the construction of \cite[prop~3]{Wise}: finite stature,
automatic in the primitive tubular case, allows us to match the edge representations,
after which Shalen's leading-coefficient argument \cite[prop~1.3]{Shalen} gives faithfulness.
Douba--Tsouvalas give a related criterion in terms of matrix entries \cite[thm~2.1]{DT1}.
Earlier nonlinear examples were constructed by Wehrfritz \cite{Wehrfritz} and Dru\c{t}u--Sapir \cite{DS},
and hyperbolic examples by Tholozan--Tsouvalas \cite{TTRF}.

Centralizing multiple HNN extensions of $\Z^2$ along cyclic subgroups are virtually special
by \cite[thm~1.1 and prop~6.1]{Woodhouse}, since the base group is a direct summand of the abelianization.
Tsipa's construction \cite[lem~3.1 and its proof]{Tsipa} gives virtual specialness
for centralizing multiple HNN extensions of finitely generated free abelian groups,
and an embedding in a right-angled Artin group in the primitive case.

\section{Intersections and partial isomorphisms}\label{sec:intersections}

Until Section~\ref{sec:graphs}, let $A\cong\Z^n$, let $C_i,D_i\leq A$ be direct summands,
and let $\phi_i:C_i\longrightarrow D_i$ be isomorphisms.
We consider the multiple HNN extension
\begin{equation}\label{eq:G}
 G=\left\langle A,t_1,\ldots,t_r\ \middle|\
 t_i^{-1}ct_i=\phi_i(c)\quad(c\in C_i,\ 1\leq i\leq r)\right\rangle.
\end{equation}
We use additive notation within lattices and multiplicative notation in ambient groups.

Let $T$ be the Bass--Serre tree of \eqref{eq:G}, and choose a vertex $v$ with stabilizer $G_v=A$.
All vertex stabilizers are conjugate to $A$.
All edge stabilizers are direct summands of both endpoint stabilizers.
Define
$$
 \mathcal I=\left\{A\cap\bigcap_{j=1}^k g_jAg_j^{-1}:
                 k\geq0,\ g_j\in G\right\}.
$$

\begin{lem}\label{lem:intersections}
Every member of $\mathcal I$ is a direct summand of $A$.
Every intersection of members of $\mathcal I$ equals the intersection of a finite subfamily.
In particular, $(G,\{A\})$ has finite stature if and only if $\mathcal I$ is finite.
\end{lem}

\begin{proof}
Recall that a subgroup $U$ of a finite-rank free abelian group is a direct summand exactly when it is \emph{pure}:
$ma\in U$, with $m\neq0$, implies $a\in U$.
Suppose $a\in A$ and $a^m$ fixes a vertex $w$ of $T$ for some $m\ne0$.
Along the path from $v$ to $w$, purity of the first edge stabilizer in $G_v$ forces $a$ to fix the first edge.
Purity at its other endpoint then forces $a$ to fix the next edge, and so on.
Thus $a$ fixes $w$.
It follows that $A\cap G_w$ is pure in $A$, as is every intersection of such subgroups.

Given any family of pure subgroups, choose a finite intersection $U$ of least rank.
For each member $W$, the pure subgroup $U\cap W\leq U$ has the same rank as $U$, so $U\cap W=U$.
Thus $U$ is the full intersection.
\end{proof}

Regard each $\phi_i$ as a partial bijection of the set $A$,
and let $\mathcal S$ be the collection generated by
$\id_A,\phi_1^{\pm1},\ldots,\phi_r^{\pm1}$ under composition of partial maps.
Its elements are isomorphisms between direct summands of $A$.
Indeed, intersections of pure subgroups are pure, and a pure subgroup of a pure subgroup is pure in $A$.

\begin{lem}\label{lem:domains}
The set of domains of elements of $\mathcal S$ is exactly $\mathcal I$.
The same holds for ranges.
Moreover, every $s\in\mathcal S$ induces an order isomorphism
$$
 \theta_s:\mathcal I_{\leq\dom(s)}\longrightarrow
                 \mathcal I_{\leq\ran(s)},\qquad U\longmapsto s(U),
 \quad
 \mathcal I_{\leq W}=\{U\in\mathcal I:U\leq W\}.
$$
\end{lem}

\begin{proof}
For a stable letter $e=t_i$, let $\phi_e=\phi_i$, and for $e=t_i^{-1}$ let $\phi_e=\phi_i^{-1}$.
If $s=\phi_{e_k}\circ\cdots\circ\phi_{e_1}$, its domain is the intersection of the stabilizers of the vertices
$$
 v,\ e_1v,\ e_1e_2v,\ \ldots,\ e_1\cdots e_kv.
$$
Indeed, membership in these successive stabilizers is exactly the condition
that every successive partial conjugation be defined.
Thus $\dom(s)\in\mathcal I$, whether or not the stable-letter word has cancellations.

Conversely, write $g=a_0e_1a_1\cdots e_ka_k$ in reduced HNN form.
Britton's lemma, applied to $g^{-1}ag$ for $a\in A$,
shows that this element lies in $A$ exactly when all successive partial conjugations are defined.
The intervening $a_j$ commute with the transported element of $A$, so they do not alter those conditions.
Hence
$$
 A\cap gAg^{-1}=\dom(\phi_{e_k}\circ\cdots\circ\phi_{e_1}).
$$
For $s\in\mathcal S$, the partial identity on its domain is $s^{-1}s$.
Products of partial identities realize finite intersections of domains.
Ranges are domains of inverse maps.

If $U\in\mathcal I$ lies in $\dom(s)$, then $s\id_U s^{-1}=\id_{s(U)}$ belongs to $\mathcal S$.
Thus $s(U)\in\mathcal I$.
Applying the same argument to $s^{-1}$ gives the asserted order isomorphism.
\end{proof}

\section{Linearity from finite stature}
\label{sec:positive}

Assume $\mathcal I$ is finite.
We first construct a representation of $A$ whose restrictions match across each edge.
We then choose matrices for the stable letters so that a reduced word with $k$ stable letters has degree $k$ in $u$.

Let $V=A\otimes_\Z\Q$ and
$$
 \mathcal L=\{U\otimes\Q:U\in\mathcal I\}\cup\{0\}.
$$
This finite family contains $V$ and all the attaching subspaces and is closed under intersections.
By Lemma~\ref{lem:domains}, each attaching isomorphism identifies the families below its domain and range.
We identify pure subgroups of $A$ with their rational spans when convenient,
and use the same symbols for the attaching maps and their rational extensions.

\subsection{Matching the edge representations}

For $W\in\mathcal L$, let $T_W=\Q p_W\oplus(V/W)$, with $A$ acting by translations:
\begin{equation}\label{eq:vertexrep}
 \rho(a)p_W=p_W+(a+W),\qquad \rho(a)|_{V/W}=I.
\end{equation}
We choose the multiplicities so that, for $W\in\mathcal L$,
the number of summands on which $W$ acts trivially depends only on $\dim W$.
Choose an integer $q>\max\{2r,|\mathcal L|\}$.
For each $W\in\mathcal L$ define a multiplicity $m_W$ by descending recursion on dimension, requiring
\begin{equation}\label{eq:weights}
 \sum_{U\supseteq W}m_U=q^{n+1-\dim W}.
\end{equation}
All $m_W$ are positive multiples of $q$.
Indeed, $m_V=q$.
Inductively, $0<m_U\leq q^{n+1-\dim U}$ for strict superspaces of $W$,
so their total contribution is at most $|\mathcal L|q^{n-\dim W}<q^{n+1-\dim W}$.
Divisibility by $q$ also follows from the recursion.

Let $\mathcal V$ be the direct sum of $m_W$ copies of $T_W$ for each $W\in\mathcal L$.
The resulting representation $\rho$ of $A$ is faithful since $m_0>0$.

Fix an attaching subspace $C$.
For $K=C\cap W$, the image of $C$ in $V/W$ is naturally $C/K$.
On restriction to $A\cap C$, each copy of $T_W$ splits as $\Q p_W\oplus(C/K)$ and a trivial complement in $V/W$.
Let $k_C(K)$ count the copies with $C\cap W=K$.
For each $K\in\mathcal L$ below $C$, we have
\begin{equation}\label{eq:cumulative}
 \sum_{K\subseteq K'\subseteq C}k_C(K')
 =\sum_{W\supseteq K}m_W=q^{n+1-\dim K}.
\end{equation}
An attaching isomorphism $\phi:C\longrightarrow D$ preserves dimension and inclusion.
Descending recursion in \eqref{eq:cumulative} gives $k_C(K)=k_D(\phi(K))$.
We can therefore pair the copies on the two sides so that their intersections correspond under $\phi$.
For each pair we match the vectors $p_W$ and identify the images of the attaching subspaces via $\phi$.
The paired translating parts have equal dimensions.
Since both representations act on $\mathcal V$, their remaining trivial complements also have equal total dimension.
This gives
\begin{equation}\label{eq:edgematch}
 \rho|_{A\cap C}\cong(\rho|_{A\cap D})\circ\phi.
\end{equation}

\subsection{Detecting pinches}

For an oriented letter $e=t_i^{\pm1}$, let $\bar e=e^{-1}$, let $C_e$ be the domain of $\phi_e$, and let $W_e=C_e\otimes\Q$.
Assign to each $e$ its own copy of $T_{W_e}$.
This is possible since every multiplicity is at least $q>2r$.
Index all the summands by $j$, using $e$ for the copy assigned to $e$.
Write $p_j$ for the distinguished vector of summand $j$.

Choose a rational basis of every $V/W$ and let $\|v\|^2$ be the sum of the squares of the coordinates.
A vector $y\in\mathcal V$ has components $\alpha_jp_j+v_j$ in these summands.
On $\mathcal U=\operatorname{Sym}^2\mathcal V$, let $x_e=p_e^2$ and let $f_e$ be the linear functional determined by
$$
 f_e(y^2)=\|v_e\|^2+\sum_{j\ne e}\alpha_j^2.
$$
A quadratic form determines a linear functional on $\mathcal U$ by polarization.
Write $\sigma(a)=\operatorname{Sym}^2\rho(a)$, so that $\sigma(a)y^2=(\rho(a)y)^2$.
This representation is faithful, since on a copy of $T_0$ it takes $p^2$ to $(p+a)^2$.
By \eqref{eq:vertexrep},
\begin{equation}\label{eq:detect}
 f_e\sigma(a)x_f=
 \begin{cases}
  1,&e\ne f,\\
  \|a+W_e\|^2,&e=f.
 \end{cases}
\end{equation}
Since $A\cap W_e=C_e$, this vanishes exactly when $e=f$ and $a\in C_e$.
For $c\in C_e$, the action on summand $e$ is trivial and every $p_j$-coefficient is preserved.
Thus $\sigma(c)x_e=x_e$ and $f_e\sigma(c)=f_e$.

\subsection{Edge matrices and faithfulness}

For each $e=t_i$, choose the linear isomorphism $L_e$ in \eqref{eq:edgematch}
from the $C_{\bar e}$-action to the $C_e$-action as follows.
Map summand $\bar e$ to summand $e$, sending $p_{\bar e}$ to $p_e$ and matching the chosen quotient bases.
Both summands are trivial on the corresponding edge groups and their dimensions agree.
Removing them subtracts one from each of $k_{W_{\bar e}}(W_{\bar e})$ and $k_{W_e}(W_e)$,
so the remaining multiplicities still match.
On the remaining direct sums, pair the distinguished vectors and translating subspaces as before,
then match the trivial complements in the quotient spaces.
Thus no other summand contributes to summand $e$.

Let $R_e=\operatorname{Sym}^2 L_e$.
The map $L_e$ preserves the squared norm between the two assigned quotient spaces
and permutes the $p_j$-coefficients in all remaining summands.
Hence $f_e((L_e y)^2)=f_{\bar e}(y^2)$, giving
\begin{equation}\label{eq:commonform}
 \sigma(c)R_e=R_e\sigma(\phi_e(c))\quad(c\in C_e),\qquad
 R_ex_{\bar e}=x_e,\qquad f_eR_e=f_{\bar e}.
\end{equation}
Let $R_{\bar e}=R_e^{-1}$.
The same identities then hold in both directions.

Choose $\epsilon_e\in\{1,-1\}$ with $\epsilon_{\bar e}=-\epsilon_e$, and let
$$
 X_e=(I+\epsilon_eu\,x_ef_e)R_e.
$$
The rank-one operator $x_ef_e:z\mapsto f_e(z)x_e$ has square zero since $f_e(x_e)=0$.
Using \eqref{eq:commonform} and the $C_e$-invariance of $x_e$ and $f_e$, we obtain
$$
 X_{\bar e}=X_e^{-1},\qquad
 \sigma(c)X_e=X_e\sigma(\phi_e(c))\quad(c\in C_e).
$$
Hence $a\mapsto\sigma(a)$ and $t_i\mapsto X_{t_i}$ define a homomorphism $\widehat\rho:G\longrightarrow\GL_N(\Q[u])$.

Let $g=a_0e_1a_1\cdots e_ka_k$ be a reduced HNN word.
For $k=0$, use faithfulness of $\sigma$.
For $k>0$, the coefficient of $u$ in $X_e$ is $\epsilon_e x_e f_{\bar e}$.
For successive factors, we have
$$
 (x_e f_{\bar e})\,\sigma(a)\,(x_h f_{\bar h})
   =(f_{\bar e}\sigma(a)x_h)\,x_e f_{\bar h}.
$$
By \eqref{eq:detect}, the scalar vanishes exactly when $h=\bar e$ and $a\in C_{\bar e}$, which is a \emph{pinch}.
Thus the coefficient of $u^k$ is a nonzero multiple of $x_{e_1} f_{\bar e_k}$ multiplied on the left
and right by the invertible endpoint matrices.
The image has degree $k$, so $\widehat\rho$ is faithful.

All determinants are nonzero rational constants.
Replacing each matrix $Y$ by $\operatorname{diag}(Y,(\det Y)^{-1})$
therefore gives a faithful representation in $\SL_{N+1}(\Q[u])$.
We have proved:

\begin{prop}\label{prop:positive}
If $(G,\{A\})$ has finite stature, then $G\hookrightarrow\SL_N(\Q[u])$ for some $N$.
\end{prop}

\section{Nonlinearity of infinite-orbit amalgams}\label{sec:nonlinear}

We will apply the next lemma to minors of matrices with polynomial entries.

\begin{lem}\label{lem:plane-orbit}
Let $M$ be an automorphism of a finite-dimensional rational vector space $V$.
Suppose the subspace $W$ has infinite $M$-orbit.
For each $e\in W$ there is a $b\in(M-I)V$ outside $W$ such that
$$
 dP_e(b)=0
$$
for every rational polynomial $P$ vanishing on $\bigcup_{j\in\Z}M^j W$.
Here $dP_e(b)$ is the coefficient of $u$ in $P(e+ub)$.
\end{lem}

\begin{proof}
Let $L=(M-I)V$ and work in $W+L$, which contains every $M^jW$ and is preserved by $M$.
Let $T$ be the common kernel in $W+L$ of the linear forms $dP_e$ above.
Since each $P$ vanishes on $W$, we have $W\subseteq T$.

Suppose $T=W$.
Choose rational coordinates $(x,y)$ in which $W$ is given by $y_1=\cdots=y_c=0$.
Choose $c$ vanishing polynomials $P_1,\ldots,P_c$ whose linear parts at $e$ are independent in the $y$-coordinates.
Each $P_i$ vanishes on $W$, so write $P_i=\sum_{h=1}^c a_{ih}(x,y)y_h$.
Then $Q=\det(a_{ih})$ satisfies $Q(e)\ne0$.
For $j\ne0$, the equations $P_i=0$ force $Q=0$ on $M^jW\Minus W$, and hence on all of $M^jW$,
since $M^jW\cap W$ is a proper subspace.
Therefore
$$
 (Q\circ M^{-j})(M^ie)=
 \begin{cases}
  Q(e),&i=j,\\
  0,&i\ne j.
 \end{cases}
$$
The polynomials $Q\circ M^{-j}$ are linearly independent, although their degrees are bounded by $\deg Q$, a contradiction.

Thus there is a $v\in T$ outside $W$.
Write $v=w+b$ with $w\in W$ and $b\in L$.
Then $b$ is still in $T$ and outside $W$.
\end{proof}

\begin{prop}\label{prop:nonlinear}
If $E$ has infinite orbit under $M\in\Aut(B)$, then $\Bcal(B,M,E)$ is not linear over any field.
\end{prop}

\begin{proof}
Write $\Gamma=(B\rtimes_M\langle t\rangle)*_E(E\times\langle s\rangle)$.
Suppose $\rho:\Gamma\to\GL_d(K)$ is faithful.
Extending scalars, assume $K$ is algebraically closed.
On each simultaneous generalized eigenspace of $\rho(B)$, the eigenvalues give a homomorphism $B\to K^\times$.
Conjugation by $\rho(t)$ permutes these finitely many spaces, so some power $M^r$ fixes all these homomorphisms.
Hence $\rho((M^r-I)B)$ consists of unipotent matrices.
The infinite orbit of $E$ implies $M^r\ne I$, so $(M^r-I)B$ is nonzero and torsion-free.
In positive characteristic its image consists of finite-order elements, contradicting faithfulness.

Assume now that $K$ has characteristic zero.
Replace $M,t$ by $M^r,t^r$.
The orbit of $E$ is still infinite.
For $b\in B$ outside the rational span of $E$, every nonzero power of $b$ lies outside $E$.
Thus $b$ and $sbs^{-1}$ freely generate by amalgam normal form.
We will find such a $b$ for which both matrices are upper unitriangular in one basis.

Let $V=B\otimes\Q$ and $W=E\otimes\Q$.
For $a\in B$, let $f(a)=\log(\rho(a)_{\mathrm u})$, where the subscript denotes the \emph{unipotent part}.
On each simultaneous generalized eigenspace, $\rho(a)_{\mathrm u}$ is $\rho(a)$ divided by its eigenvalue.
The logarithm is a finite polynomial in $\rho(a)_{\mathrm u}-I$.
For commuting matrices, unipotent parts multiply and their logarithms add.
Thus $f$ extends $\Q$-linearly to $V$, its values are commuting nilpotent matrices, and
$$
 f(Mz)=\rho(t)f(z)\rho(t)^{-1}\qquad(z\in V).
$$
Choose $e\in E$ where the ranks of $f(z)^k$, $1\le k\le d$, are simultaneously maximal on $W$.
Indeed, for each $k$ of positive maximal rank choose a minor of that size which is nonzero somewhere on $W$.
The product of the chosen minors is a nonzero polynomial on $W$, so it cannot vanish on the entire integer lattice $E$.
Let $X=f(e)$.
By conjugacy, the bounds $\rank(f(z)^k)\leq\rank(X^k)$ hold on every $M^j W$.

Since $E=B\cap W$, the $M^jW$ are pairwise distinct.
Apply Lemma~\ref{lem:plane-orbit} at $e$, and multiply the resulting $b$ by a positive integer so that $b\in(M-I)B$.
In particular $\rho(b)$ is unipotent.
The same $b$ kills the linear parts at $e$ of $K$-polynomials vanishing on these rational subspaces.
Indeed, expanding their coefficients in a basis of their finite-dimensional $\Q$-span
gives rational polynomials vanishing on the same subspaces.

Let $Y=f(b)$.
The minors expressing the rank bounds have zero derivative at $e$ in the direction $b$.
We deduce that
\begin{equation}\label{eq:rank-tangent}
 X^{k-1}Y(\ker X^k)\ \subseteq\ \operatorname{im}X^k
 \qquad(1\leq k\leq d).
\end{equation}
Indeed, the derivative of $f(z)^k$ is $kX^{k-1}Y$, since $X$ and $Y$ commute.
For a matrix of rank $r$, choose row and column bases in which it is $\operatorname{diag}(I_r,0)$.
The derivatives of the $(r+1)$-minors bordering $I_r$ are the entries of the lower-right block of the derivative.
Their vanishing says precisely that the derivative sends the kernel into the image.

Filter $\ker X$ by $F_j=\ker X\cap\operatorname{im}X^j$, $0\leq j\leq d$.
If $v=X^jw\in F_j$, then $X^{j+1}w=0$, so \eqref{eq:rank-tangent} gives $Yv\in F_{j+1}$ for $j<d$.
Thus $\rho(b)=\exp Y$ acts trivially on each $F_j/F_{j+1}$.
Since $s$ centralizes $e$, $\rho(s)$ commutes with $X$ and preserves every $F_j$.
Hence $\rho(sbs^{-1})$ acts trivially on the same quotients.
Both matrices commute with $X$.
For $1\leq i\leq d$, the map $X^{i-1}$ induces an equivariant isomorphism
$$
 \ker X^i/\ker X^{i-1}\longrightarrow F_{i-1}.
$$
Pull back the filtration $F_{i-1}\supseteq F_i\supseteq\cdots\supseteq F_d=0$ to each quotient.
Together these give a filtration of $K^d$ on whose successive quotients both matrices act trivially.
Refining to a complete flag puts both matrices in the upper unitriangular group, which is nilpotent.
This contradicts faithfulness on $\langle b,sbs^{-1}\rangle$.
\end{proof}

\pagebreak
\section{Infinite stature produces an infinite-orbit amalgam}
\label{sec:extraction}

\subsection{A congruence lemma}

\begin{lem}\label{lem:congruence}
Let $U$ be a finite-rank free abelian group and let $M\in\Aut(U)$ satisfy $M\equiv I\pmod3$.
If a direct summand $E\leq U$ has finite $M$-orbit, then $M(E)=E$.
\end{lem}

\begin{proof}
First observe that a lattice automorphism $T\equiv I\pmod3$ fixes each of its periodic vectors.
Otherwise take a vector $z$ of least period $m>1$, choose a prime $p\mid m$, and let $S=T^{m/p}=I+3C$.
Then $(I+S+\cdots+S^{p-1})(S-I)z=0$.
If $p\ne3$, the first factor is $pI$ modulo $3$ and hence invertible over $\Q$.
If $p=3$, it is $3(I+3C+3C^2)$, again invertible over $\Q$.
Both cases give $Sz=z$, contrary to the choice of $m$.

Let $d=\rank E$ and let $z$ be the exterior product of a basis of $E$.
If $M^k(E)=E$, then $(\bigwedge^dM)^k z=\pm z$.
Thus $z$ is periodic under $\bigwedge^dM\equiv I\pmod3$ and hence fixed.
It follows that $M$ preserves the rational span of $E$, and therefore $E$ itself by purity.
\end{proof}

\subsection{An infinite orbit}

\begin{lem}\label{lem:orbit}
If $\mathcal I$ is infinite, there exist $U,E\in\mathcal I$, $E\leq U$,
and $g\in G$ such that $gUg^{-1}=U$ and the subgroups $g^jEg^{-j}$ are all distinct.
\end{lem}

\begin{proof}
Let $\mathcal P=\{\theta_s:s\in\mathcal S\}$ be the partial bijections of $\mathcal I$ from Lemma~\ref{lem:domains}.
They are closed under composition and inversion and are generated by the finite set
$F=\{\theta_{\phi_i},\theta_{\phi_i^{-1}}, \theta_{\id_A}\}$.
The domain and range of each map have largest members of equal rank.
This is the \emph{rank} of the map.
Composition cannot increase rank.
Moreover, if $p,q,pq$ all have rank $d$, then the range of $q$ equals the domain of $p$:
their largest members are pure rank-$d$ subgroups whose intersection has rank $d$, so they coincide.
Thus such a composition restricts neither map.

Suppose, for contradiction, that for every $U\in\mathcal I$ and every partial word $s$ with domain and range $U$,
every $E\in\mathcal I_{\leq U}$ has finite orbit under $s$.
Two such words that agree on $U/3U$ induce the same permutation of $\mathcal I_{\leq U}$.
Indeed, the inverse of one composed with the other is the identity modulo $3$,
so Lemma~\ref{lem:congruence} makes it fix each $E$.
Thus only finitely many permutations of $\mathcal I_{\leq U}$ arise in this way.
More generally, there are only finitely many maps in $\mathcal P$ with a given domain and range,
since composing with the inverse of any one of them gives a permutation at the domain.

We now prove that $\mathcal P$ is finite, by descending induction on rank.
Suppose there are only finitely many maps of rank greater than $d$.
Let $B_d$ be the finite set of rank-$d$ maps which are generators or have the form $ha$,
where $h$ has rank greater than $d$ and $a\in F$.

Every contiguous factor of a word has rank at least that of the whole word.
Thus a word of rank $d$ can be written $b_1\cdots b_kh$,
where each $b_i$ lies in $B_d$ and $h$ is empty or has rank greater than $d$:
repeatedly remove the shortest prefix of rank $d$.
Every consecutive product of the $b_i$ has rank $d$.
Its domain is therefore that of its last factor, and its range that of its first.
These belong to a finite list, with only finitely many maps between each pair.
The induction hypothesis gives only finitely many possibilities for $h$, proving the step.

But $\mathcal P$ contains a distinct partial identity on $\mathcal I_{\leq U}$ for every $U\in\mathcal I$.
This is a contradiction.
Some partial word $s:U\to U$ has a member $E\leq U$ with infinite orbit.
The word defining $s$ gives the required $g\in G$.
\end{proof}

The maps $\theta_s$ give Munn's representation \cite{Munn}.
The rank induction is a special case of Hotzel's finiteness theorem \cite{Hotzel}.

\subsection{Finding a boundary edge}

\begin{prop}\label{prop:extract}
If $\mathcal I$ is infinite, then $G$ contains an infinite-orbit amalgam $\Bcal(B,M,E)$ with $2\leq\rank B\leq n$.
\end{prop}

\begin{proof}
Take $U,E_0,g$ from Lemma~\ref{lem:orbit}.
Express $E_0=A\cap\bigcap_{i=1}^kG_{w_i}$ using finitely many vertices.
Since $E_0\leq U\leq A$, we also have $E_0=\bigcap_i(U\cap G_{w_i})$.
If each $U\cap G_{w_i}$ had finite orbit under $g$, a common positive power of $g$ would preserve them all, and hence $E_0$.
Therefore there is a vertex $w$ for which $U\cap G_w$ has infinite $g$-orbit.

Write the path from $v$ to $w$ as $v=v_0,v_1,\ldots,v_\ell=w$, and let $F_j=U\cap G_{v_j}$.
These form a descending chain: every element of $U$ fixes $v$, so fixing $v_j$ also forces it to fix the intervening path.
Since $F_0=U$ is $g$-invariant, there is a first $j$ for which $F_j$ has infinite $g$-orbit.
Choose a positive power $h$ of $g$ that normalizes $B=F_{j-1}$, and let $E=F_j$.
The $h$-orbit of $E$ is still infinite.

Let $p=v_{j-1}$, $q=v_j$, and $e=[p,q]$.
We have
\begin{equation}\label{eq:boundary}
 p\in T_B:=\Fix_T(B),\qquad q\notin T_B,\qquad
 B\cap G_e=E.
\end{equation}
The last equality follows since $B=U\cap G_p$ and $E=U\cap G_q$.
The subgroup $E$ is pure in $B$, by purity of $G_e$ in $G_p$.
Thus it is a direct summand.

The element $h$ is hyperbolic.
Otherwise, project an $h$-fixed vertex to the nonempty $h$-invariant subtree $T_B$.
Its projection is fixed by both $h$ and $B$.
The stabilizer of that vertex is abelian, so $h$ centralizes $B$, contradicting the infinite orbit of $E$.
Since $T_B$ is $h$-invariant, it contains the axis of $h$.
Every element of $B$ fixes that axis pointwise.
Consequently,
$$
 N=\langle B,h\rangle\cong B\rtimes_M\Z,
 \qquad M(b)=hbh^{-1}\quad(b\in B),
$$
and every element of $N\Minus B$ is hyperbolic: on the axis it acts by a nonzero power of the translation induced by $h$.
It follows that
\begin{equation}\label{eq:Nintersection}
 N\cap G_e=E.
\end{equation}

The edge stabilizer is proper in $G_p$, since $B$ does not fix $e$.
As all vertex stabilizers have rank $n$, and $G_e$ is a direct summand, $\rank G_e<n$ and $G_e$ is also proper in $G_q$.
Choose $x\in G_q\Minus G_e$.
Purity gives $x^m\notin G_e$ for every $m\neq0$.
Since $G_q$ is abelian,
$$
 H=\langle E,x\rangle\cong E\times\Z,
 \qquad H\cap G_e=E.
$$

We show that the natural map $N*_E H\longrightarrow G$ is injective.
For this argument, regard subtrees as sets of vertices.
Let $\Omega$ be the half-tree beyond $e$ containing $q$.
By \eqref{eq:boundary}, it is a component of $T\Minus T_B$.
The group $N$ preserves $T_B$, so permutes these components.
Its stabilizer of $\Omega$ is its stabilizer of the boundary edge $e$, which equals $E$ by \eqref{eq:Nintersection}.
Hence
\begin{equation}\label{eq:ping1}
 n\Omega\cap\Omega=\varnothing\qquad(n\in N\Minus E).
\end{equation}
Every $y\in H\Minus E$ fixes $q$ but moves $e$.
It therefore sends the other half-tree strictly into the $q$-side:
\begin{equation}\label{eq:ping2}
 y(T\Minus\Omega)\subseteq\Omega\Minus\{q\}.
\end{equation}
A cyclically reduced amalgam word of length at least two can, after conjugation, be written $y_1n_1\cdots y_kn_k$,
with $y_i\in H\Minus E$ and $n_i\in N\Minus E$.
Equations~\eqref{eq:ping1} and \eqref{eq:ping2}, applied from right to left,
show that this word sends $q$ into $\Omega\Minus\{q\}$, and so is not the identity.
Nontrivial words conjugate into one of the factors also remain nontrivial.
The map is therefore injective.

We have embedded
$$
 N*_E H\cong(B\rtimes_M\Z)*_E(E\times\Z).
$$
By construction, $E$ has infinite $M$-orbit.
Finally, $B\leq U\leq A$ gives $\rank B\leq n$, and an infinite orbit of a summand requires $\rank B\geq2$.
\end{proof}

\section{Consequences in the one-vertex case}

Propositions~\ref{prop:positive}, \ref{prop:nonlinear},
and \ref{prop:extract} prove Theorem~\ref{thm:graphs} for \eqref{eq:G}:
(i)$\Rightarrow$(iii)$\Rightarrow$(ii)$\Rightarrow$(iv), and failure of (i) produces the subgroup forbidden in (iv).

\begin{cor}\label{cor:model}
For every lattice $B$, automorphism $M$, and direct summand $E\leq B$,
the group $\Bcal(B,M,E)$ is linear if and only if $E$ has finite orbit under $M$.
In the linear case it embeds in $\SL_N(\Q[u])$.
\end{cor}

\begin{proof}
Regard this group as the multiple HNN extension with one full-domain automorphism $M$ and one identity map on $E$.
If the orbit of $E$ is finite, take all intersections of its members, including $B$ as the empty intersection.
This finite family is preserved by $M^{\pm1}$ and closed under intersection with $E$.
It therefore contains the domains of all words in the partial maps, so Lemma~\ref{lem:domains} gives finite stature.
For an infinite orbit, Proposition~\ref{prop:nonlinear} applies.
\end{proof}

\begin{cor}\label{cor:Heisenberg}
The groups $\Gamma=H*_{\langle a\rangle}\langle a,s\mid[a,s]=1\rangle$
and $D=H*_{\langle a\rangle}H$ are residually torsion-free nilpotent and nonlinear over every field.
\end{cor}

\begin{proof}
Take $B=\Z a\oplus\Z b$, $M(a)=a+b$, $M(b)=b$, and $E=\Z a$.
Then $\Gamma=\Bcal(B,M,E)$ and $M^j(E)=\Z(a+jb)$ are pairwise distinct,
so Corollary~\ref{cor:model} proves nonlinearity over every field.
Normal form embeds $\Gamma$ in $D$, using $\langle a,b\rangle$ in the second factor.

Caprace--Marquis \cite[rem~5.3 and ex~5.6]{CM} prove that the rational Heisenberg double
along a standard noncentral one-parameter subgroup is residually torsion-free nilpotent.
Each integral factor meets the shared rational line in exactly $\langle a\rangle$,
so normal form embeds $D$ in that rational double.
The residual property passes to $D$ and $\Gamma$.
\end{proof}

\section{Graphs of groups}\label{sec:graphs}

Let $G$ split as a finite connected primitive graph $\mathcal G$ of finitely generated free abelian groups.
Write $Y$ for its underlying graph and $A_v\cong\Z^{n_v}$ for its vertex groups.
For an oriented edge $e:v\to w$, write $C_e\leq A_v$ and $C_{\bar e}\leq A_w$ for its two images,
and $\phi_e:C_e\to C_{\bar e}$ for the attaching isomorphism.
Our path convention is $ce=e\phi_e(c)$.

\begin{rem}
Stature depends on the splitting.
In the Heisenberg group $H$ of Section~\ref{sec:introduction}, the normal vertex group $A=\langle a,b\rangle$ has finite stature.
Attach a cyclic leaf with group $C=\langle a\rangle$ along the identity at the leaf.
The group is unchanged, but $A\cap t^j C t^{-j}=\langle ab^j\rangle$ gives infinitely many intersections
for the new vertex-group family.
Since $H$ is linear, reducedness is needed for linearity to imply finite stature.
\end{rem}

\subsection{An embedding into a multiple HNN extension}

For each vertex $v$ of $Y$, choose a lift $\widetilde v$ in the Bass--Serre tree $T$,
identify $A_v=G_{\widetilde v}$, and let
$$
 \mathcal I_v=\left\{A_v\cap\bigcap_{j=1}^kG_{z_j}:
                         k\geq0,\ z_j\in V(T)\right\}.
$$
As in Lemma~\ref{lem:intersections}, these are direct summands of $A_v$,
and the vertex groups have finite stature exactly when every $\mathcal I_v$ is finite.

The members of $\mathcal I_v$ are precisely the domains of compositions of edge partial isomorphisms
along paths starting at $v$.
The constant path has domain $A_v$.
As in Lemma~\ref{lem:domains}, a path domain is the intersection of its prefix stabilizers.
Conversely, the geodesic in $T$ from $\widetilde v$ to $z$ gives a path with domain $A_v\cap G_z$.
Vertex-group letters can be omitted because they commute with the element being transported.
Following a path by its reverse gives the identity on its domain,
so concatenating such round trips realizes finite intersections of domains.

\begin{lem}\label{lem:graph-embedding}
Let $A_*=\bigoplus_{v\in V(Y)}A_v$, and regard each $A_v$ as a coordinate summand.
Choose one orientation of each geometric edge and form
$$
 \widehat G=\left\langle A_*,\tau_e\ (e\in E^+(Y))\ \middle|\
             \tau_e^{-1}c\tau_e=\phi_e(c)\quad(c\in C_e)\right\rangle .
$$
Then $G$ embeds in $\widehat G$.
The vertex groups of $G$ have finite stature if and only if $A_*$ has finite stature in $\widehat G$.
\end{lem}

\begin{proof}
Let $\tau_{\bar e}=\tau_e^{-1}$ and use the based-path description of $G$.
Send each vertex letter to its coordinate summand and each edge letter $e$ to $\tau_e$.
We retain all edge letters in path words, including those belonging to a maximal tree.
This respects the path relations.
A pinch in the image would already be a pinch in the path word, and a nontrivial vertex element remains nontrivial.
The resulting map on based loops is therefore injective.

Let $\mathcal I_*$ denote the family of intersections for $(\widehat G,A_*)$.
We have
\begin{equation}\label{eq:graph-ideals}
 \bigcup_v\bigl(\mathcal I_v\Minus\{A_v\}\bigr)
 \ \subseteq\ \mathcal I_*
 \ \subseteq\ \{0,A_*\}\cup\bigcup_v\mathcal I_v .
\end{equation}
Indeed, a path of positive length in $Y$ has the same domain in $A_*$ as in its initial coordinate summand.
This gives the first inclusion.
For the second, Lemma~\ref{lem:domains} realizes every member of $\mathcal I_*$ as the domain of a word in the edge maps.
A word of positive length with nonzero domain traces a path in $Y$,
since a mismatch between two successive edges would force the transported element into the intersection
of distinct coordinate summands.
The empty word has domain $A_*$.
The last claim follows since $Y$ is finite.
\end{proof}

\begin{prop}\label{prop:graphs-positive}
Let $G$ split as a finite connected primitive graph of finitely generated free abelian groups.
If the vertex groups have finite stature, then $G\hookrightarrow\SL_N(\Q[u])$ for some $N$.
\end{prop}

\begin{proof}
Each edge image is a direct summand of $A_*$.
Apply Proposition~\ref{prop:positive} to $\widehat G$ and restrict to $G$.
\end{proof}

\subsection{An infinite orbit at a vertex}

\begin{lem}\label{lem:graph-orbit}
If the vertex groups have infinite stature, there exist a vertex $v$, subgroups $E\leq U$ in $\mathcal I_v$,
and $g\in G$ such that $gUg^{-1}=U$ and $E$ has infinite orbit under conjugation by $g$.
\end{lem}

\begin{proof}
By Lemma~\ref{lem:graph-embedding}, $\mathcal I_*$ is infinite.
The proof of Lemma~\ref{lem:orbit} applied to $\widehat G$ gives $E\leq U$ in $\mathcal I_*$
and a word in the edge maps with domain and range $U$, inducing an automorphism $M$ under which $E$ has infinite orbit.
Thus $0<E<U$ and $M\neq I$.
The word has positive length and nonzero domain, so it traces a path in $Y$.
Both endpoint summands contain $U\neq0$, hence the path is closed at some $v$ and $U\in\mathcal I_v$.
Since $E$ is a nonzero proper subgroup of $A_*$, its realizing word also has positive length.
Its path starts at $v$ because $E\leq A_v$, so $E\in\mathcal I_v$.
With basepoint $v$ the closed path realizes $M$ by conjugation in $G$.
\end{proof}

\subsection{Negative direction}

\begin{prop}\label{prop:graphs-negative}
If $\mathcal G$ is reduced and $(G,\{A_v\})$ has infinite stature,
then $G$ contains an infinite-orbit amalgam $\Bcal(B,M,E)$ with $2\leq\rank B\leq\max_v n_v$.
\end{prop}

\begin{proof}
Start with $U,E_0,g$ from Lemma~\ref{lem:graph-orbit} and repeat the proof of Proposition~\ref{prop:extract}.
The first nonperiodic intersection along a path gives $E\leq B\leq U$, a normalizing hyperbolic element $h$,
and a boundary edge $e=[p,q]$ of $\Fix(B)$, with $B\cap G_e=E$ and $E$ of infinite $h$-orbit.
The only use there of equal vertex ranks was to deduce that $G_e<G_q$ from $G_e<G_p$.
For non-loop edges reducedness gives both proper inclusions; for loop edges they follow from purity and equal endpoint ranks.
Choose $x\in G_q\Minus G_e$.
The same ping-pong proof embeds
$$
 (B\rtimes_M\langle h\rangle)
       *_E(E\times\langle x\rangle)
$$
in $G$, where $M(b)=hbh^{-1}$ for $b\in B$.
Finally $B\leq U\leq A_v$ gives the rank bound.
\end{proof}

\begin{proof}[Proof of Theorem~\ref{thm:graphs}]
Proposition~\ref{prop:graphs-positive} gives (i)$\Rightarrow$(iii), and passage to $\Q(u)$ gives (iii)$\Rightarrow$(ii).
Proposition~\ref{prop:nonlinear} gives (ii)$\Rightarrow$(iv).
Proposition~\ref{prop:graphs-negative} gives (iv)$\Rightarrow$(i) and the rank bound.
\end{proof}

\begin{cor}\label{cor:graphs-cyclic}
Let $G$ split as a finite connected graph of finitely generated free abelian groups
with cyclic direct summands as edge images.
Then $G$ embeds in $\SL_N(\Q[u])$ for some $N$.
\end{cor}

\begin{proof}
At each vertex take $0$, the whole vertex group, and the finitely many incident cyclic summands.
This family is closed under intersections.
The family members contained in an edge image are $0$ and that image,
so the attaching isomorphisms preserve these families.
Domains of all compositions therefore belong to these finite families.
Stature is finite, so Proposition~\ref{prop:graphs-positive} applies.
\end{proof}

\subsection{Residual finiteness and virtual primitivity}
\label{sec:residual-finiteness}

Andreadakis--Raptis--Varsos characterize residual finiteness for a single HNN extension
with finitely generated abelian base \cite[thm, p.~496]{ARV}.
The following proposition extends the tubular virtual-primitivity criterion of Hoda--Wise--Woodhouse \cite[thm~4.3]{HWW}.

For the rest of this section we allow arbitrary injective attaching maps.
A splitting is \emph{virtually primitive} if the action of some finite-index subgroup
on its Bass--Serre tree has edge stabilizers that are direct summands of both endpoint stabilizers.
A loop is \emph{strictly ascending} if exactly one of its attaching maps is surjective.

\begin{prop}\label{prop:rf-primitive}
Let $G$ split as a finite connected reduced graph $\mathcal G$ of finitely generated free abelian groups.
The splitting is virtually primitive if and only if $G$ is residually finite and $\mathcal G$ has no strictly ascending loop.
\end{prop}

\begin{proof}
First suppose the splitting is primitive.
Reduce all vertex and edge groups modulo $m$: purity gives $C_e\cap mA_v=mC_e$, so the result is a graph of finite groups.
For any nontrivial reduced path word, choose $m$ preserving the finitely many nonmembership conditions
in edge images, or its nonzero vertex element if its length is zero.
Such an $m$ exists because $A_v/C_e$ is free abelian.
The image word is nontrivial in a virtually free group, so a further finite quotient detects it.
Thus $G$ is residually finite.
Residual finiteness passes to finite-index overgroups, proving this implication also for virtually primitive splittings.

Primitivity is preserved on passing to subgroups,
so we may choose a finite-index normal subgroup $K$ witnessing virtual primitivity.
Suppose a strictly ascending loop gives $t^{-1}At=\phi(A)<A$, with $d=[A:\phi(A)]>1$, and let $A_0=K\cap A$.
Normality gives $\phi(A_0)=K\cap\phi(A)\leq A_0$.
Since $[\phi(A):\phi(A_0)]=[A:A_0]$, multiplicativity of index gives
$$
 [A_0:\phi(A_0)]=[A:\phi(A)]=d.
$$
Thus the induced edge stabilizer is a proper finite-index subgroup of an endpoint stabilizer, contradicting primitivity.

Conversely, assume residual finiteness and the absence of strictly ascending loops.
Reducedness implies that each edge stabilizer is either proper in both endpoint stabilizers or equal to both.
For an edge of the first kind, write its endpoint stabilizers as $A,B$ and its stabilizer as $E=A\cap B$.
Let
$$
 S=\{a\in A:a^m\in E\text{ for some }m\geq1\}
$$
be the \emph{saturation} of $E$ in $A$.
The group $S/E$ is finite.
Choose $x\in B\Minus E$ and one representative $a$ of each nontrivial coset in $S/E$.
Adjacent vertex stabilizers generate their amalgam over the edge stabilizer,
so normal form in $A*_E B\leq G$ gives $[a,x]\neq1$ for each such $a$.
Residual finiteness provides a finite quotient $q$ in which this commutator survives.
Since $x$ centralizes $E$, we have $q(a)\notin q(E)$.
Intersect the kernels of these quotients, over all such cosets
and both incidences of finitely many representative edges, to obtain a finite-index normal subgroup $K\lhd G$.
For every incidence, $K\cap S\subseteq E$: an element of $K$ in a nontrivial coset $aE$ would contradict $q(a)\notin q(E)$.
Consequently $K\cap E$ is pure in $K\cap A$.
Normality gives the same conclusion at all translates of the representative edges.
Edges whose stabilizer equals both endpoint stabilizers already satisfy the required condition.
The induced splitting of $K$ is therefore primitive.
\end{proof}

\begin{cor}\label{cor:nonprimitive}
Let $G$ split as a finite connected reduced graph $\mathcal G$ of finitely generated free abelian groups,
with no strictly ascending loop.
Then $G$ is linear over a field if and only if $G$ is residually finite and the vertex groups have finite stature.
In this case $G\hookrightarrow\SL_N(\Q[u])$ for some $N$.
\end{cor}

\begin{proof}
A finitely generated linear group is residually finite.
For residually finite $G$, Proposition~\ref{prop:rf-primitive}
gives a finite-index normal subgroup $K$ whose induced splitting is primitive.
Finiteness of stature is unchanged: for $m=[G:K]$, the map $J\mapsto J\cap K$
between the vertex-intersection families is onto, and its fibre over $U$
consists of subgroups between $U$ and $\{a\in A_v:ma\in U\}$, whose quotient by $U$ is finite.
If stature is finite, Proposition~\ref{prop:graphs-positive} gives $K\hookrightarrow\SL_d(\Q[u])$.
Induce this representation to $G$ and apply $P\mapsto\operatorname{diag}(P,\det(P)^{-1})$.

Suppose stature is infinite.
Apply Lemma~\ref{lem:graph-orbit} and the boundary construction of Proposition~\ref{prop:extract} to $K$,
retaining its notation, but writing $G_z$ for stabilizers in $G$.
Thus $E=B\cap G_e$ is pure in $B$, and $G_e<G_p$.
Reducedness and the absence of strictly ascending loops give $G_e<G_q$.
Choose $s\in G_q\Minus G_e$ and $b\in B\Minus E$, and let $x=sbs^{-1}$.
Then $x$ centralizes $E$ and fixes $sp$; purity ensures that every nonzero power of $x$ moves $q$.
Hence $H=\langle E,x\rangle\cong E\times\Z$.
Every $y\in H\Minus E$ fixes $sp$ and moves $q$, and $p,q,sp$ is a geodesic.
Thus \eqref{eq:ping2} still holds, while \eqref{eq:ping1} is unchanged.
The same ping-pong proof embeds $\Bcal(B,M,E)$ in $G$,
contradicting Proposition~\ref{prop:nonlinear} if $G$ is linear.
\end{proof}

%
%
%

\section*{Tool Use}
I used LLMs to explore examples and proof strategies,
check arguments and references, and revise the exposition.

\end{document}